\documentclass[11pt,reqno]{amsart}
\usepackage{amsmath,amssymb,amsthm}
\usepackage{tikz}
\usetikzlibrary{arrows.meta}
\usepackage[hidelinks]{hyperref}
\hypersetup{pdftitle={Polynomial coherence and uppers to zero in one and two variables},
  pdfsubject={Commutative algebra},pdfauthor={}}
\calclayout
\allowdisplaybreaks[2]
\newtheorem{theorem}{Theorem}[section]
\newtheorem{proposition}[theorem]{Proposition}
\newtheorem{lemma}[theorem]{Lemma}
\newtheorem{corollary}[theorem]{Corollary}
\theoremstyle{definition}
\newtheorem{example}[theorem]{Example}
\theoremstyle{remark}

\newcommand{\pp}{\mathfrak p}
\newcommand{\mm}{\mathfrak m}
\newcommand{\qq}{\mathfrak q}
\newcommand{\nn}{\mathfrak n}

\newcommand{\cU}{\mathcal U}
\newcommand{\Frac}{\operatorname{Frac}}
\newcommand{\Spec}{\operatorname{Spec}}
\newcommand{\coker}{\operatorname{coker}}
\newcommand{\trdeg}{\operatorname{trdeg}}
\newcommand{\Syz}{\operatorname{Syz}}
\newcommand{\tagref}[1]{\href{https://stacks.math.columbia.edu/tag/#1}{\texttt{#1}}}
\newcommand{\stage}[1]{\par\smallskip\noindent\emph{#1}\enspace}
\numberwithin{equation}{section}

\begin{document}
\title[Polynomial Coherence in One and Two Variables]{A Counterexample to a Fifty-Year-Old Conjecture on Polynomial Coherence}

\author{Hwankoo Kim}
\address{Department of Computer Engineering, Hoseo University, Asan 31499, Republic of Korea.}
\email{hkkim@hoseo.edu}

\date{\today}


\begin{abstract}
We disprove a fifty-year-old conjecture of Greenberg and Vasconcelos by constructing a four-dimensional local GCD domain $R$ such that $R[X]$ is coherent but $R[X,Y]$ is not. One three-generated ideal detects failure
of coherence precisely over the closed point of $\Spec R$.
For a domain $D$ with fraction field $K$, coherence in $n$ variables
over $D+wK[w]_{(w)}$ is equivalent to coherence of $D[T_1,\ldots,T_n]$
together with finite generation of its prime ideals contracting to zero
in $D$. We construct a three-dimensional stably coherent local unique
factorization domain for which this finiteness condition first fails
in two variables. We compute the successive colon ideals and the least
degrees of the new equations. A principal quotient gives a two-dimensional
stably coherent local domain for which the condition fails in one variable.
\end{abstract}
\maketitle

\section{Introduction}\label{sec:intro}

How many polynomial variables are needed to detect a failure of
coherence? An ideal generated by a finite list of polynomials is
finitely presented precisely when the relations on that list admit
a finite generating set. The Hilbert basis theorem guarantees this
property in every finite number of variables over a Noetherian ring.
Over a coherent ring the relations on each finite list of coefficients
are finitely generated, but this gives no immediate bound on the
degrees needed for the polynomial relations. We show that even the
full one-variable test can miss a two-variable obstruction.

\subsection{The two questions}
Throughout, rings are commutative with identity, homomorphisms preserve
the identity, and modules are unital. A domain is nonzero. We write
$D^{[n]}=D[T_1,\ldots,T_n]$ for a polynomial ring in $n$ independent
indeterminates, with $D^{[0]}=D$. A ring $D$ is \emph{coherent} if
every finitely generated ideal is finitely presented as a $D$-module.
It is \emph{stably coherent} if $D^{[n]}$ is coherent for every
$n\geq0$ \cite[Chapters~2 and~7]{Glaz}.

Soublin's example \cite{Soublin} shows that a coherent ring may lose
coherence on adjoining the first variable. One version uses a countable
product of copies of $\mathbb Q[[a,b]]$ \cite[Example~7.3.13]{Glaz}.
On the positive side, Greenberg and Vasconcelos proved stable coherence
for semihereditary rings and for coherent rings of global dimension two
\cite[\S3 and Theorem~4.3]{GreenbergVasconcelos}. Their proofs treat
the variables together. They asked whether coherence in one variable
already implies stable coherence \cite[p.~59]{GreenbergVasconcelos}.
Glaz and Vasconcelos recorded this as Conjecture $C_1$
\cite[p.~214]{GlazVasconcelos}. It was subsequently listed by Chapman
and Glaz \cite[Problem~64]{ChapmanGlaz} and discussed by Glaz and Schwarz
\cite[p.~131]{GlazSchwarz}. A positive answer for the step from one
to two variables over every base ring would give the general result
by taking successive polynomial rings as new bases.

Our first theorem disproves $C_1$ and locates the failure of
coherence. A \emph{GCD domain} is a domain in which
each pair of nonzero elements has a greatest common divisor. We use
$\kappa(Q)$ for the residue field at a prime $Q$.

\begin{theorem}\label{thm:main}
For every field $k$ there exists a four-dimensional local GCD domain
$(R,\nn)$ containing $k$ with the following properties.
\begin{enumerate}
\item $R[T]$ is coherent.
\item For every $n\geq2$ and every $Q\in\Spec R^{[n]}$, the ring
$(R^{[n]})_Q$ is coherent if and only if $Q\cap R\ne\nn$.
In particular $R^{[n]}$ is not coherent for any $n\geq2$.
\item There are $x,z,u_0,w\in R$ such that, in $R[X,Y]$, the ideal
\[
                 (xX-z,\ xY-u_0,\ w)
\]
is not finitely presented. Its displayed generators have a countably
generated module of relations whose tensor product with $\kappa(Q)$
has countably infinite dimension at every prime $Q$ over $\nn$.
Every ideal of $R[X,Y]$ generated by at most two elements is finitely
presented.
\end{enumerate}
\end{theorem}

The second question concerns the equations that remain after
denominators are cleared. For a domain $D$ with fraction field $K$,
an \emph{upper to zero} in $D^{[n]}$ is a nonzero prime ideal $P$
such that $P\cap D=0$. These are precisely the contractions of
nonzero primes of $K^{[n]}$. Conjecture $C_2$ of Glaz and Vasconcelos
\cite[pp.~214--216]{GlazVasconcelos} asks whether stable coherence
of $D$ forces all these contractions to be finitely generated. In one
variable this holds for coherent integrally closed domains
\cite[Lemma~4.7 and Corollary~4.8]{GlazVasconcelos}. In particular,
over a unique factorization domain (UFD) a primitive polynomial
generates each such prime by Gauss's lemma.

The next theorem distinguishes the role of the number of variables
from that of integral closedness. All evaluation maps fix the
coefficient domain.

\begin{theorem}\label{thm:upper}
For every field $k$ there is a three-dimensional stably coherent
local UFD $(A,\mm)$ containing $k$ and there are $x,z,u_0\in\mm$,
$x\ne0$, with the following properties. Put $K=\Frac(A)$,
$s=z/x$, and $t=u_0/x$.
\begin{enumerate}
\item The kernel $J$ of evaluation at $(s,t)$ in $A[X,Y]$ is an
upper to zero that is not finitely generated. For
$J_0=(xX-z,xY-u_0)$, the ideals $(J_0:x^n)$ increase strictly
at every step and have union $J$.
\item The domain $A[s]$ is stably coherent, and evaluation at $t$
in $A[s][Y]$ has a non-finitely generated kernel.
\item The ring $D=A/zA$ is a two-dimensional stably coherent local
domain. In $D[Y]$ the upper to zero obtained by evaluation at
$\bar u_0/\bar x\in\Frac(D)$ is not finitely generated.
\end{enumerate}
\end{theorem}

\subsection{The construction and its relation to earlier work}
Theorem~\ref{thm:upper} disproves $C_2$ even in one variable.
To see how its two-variable example also gives Theorem~\ref{thm:main},
we use a pullback.
For a domain $D$ with field of fractions $K$ and a new indeterminate
$w$, put $R_D=D+wK[w]_{(w)}$. In Section~\ref{sec:criterion} we prove
the fixed-variable criterion
\begin{equation}\label{eq:intro}
 R_D^{[n]}\text{ is coherent}
 \ \Longleftrightarrow\
 \begin{cases}
 D^{[n]}\text{ is coherent, and}\\
 \text{every upper to zero in }D^{[n]}\text{ is finitely generated.}
 \end{cases}
\end{equation}
Greenberg and Vasconcelos \cite[Proposition~4.1]{GreenbergVasconcelos}
gave a sufficient condition for coherence in a cartesian square with
a Noetherian quotient and flatness hypotheses. Costa, Mott and Zafrullah
\cite[Theorems~4.31 and~4.32]{CMZ} proved that $D+wK[w]$ is coherent
exactly when $D$ is coherent, and obtained stable coherence when $D$
is Noetherian. The pullback here is a localization of that construction.
For more general conductor squares, Boynton and Sather-Wagstaff
\cite[Definition~2.6 and Theorem~4.5]{BSW} give a transfer result under
additional conditions on the square and its finitely generated ideals.
For the specific pullback in \eqref{eq:intro}, the criterion isolates
the precise contraction condition in each number of variables.

Section~\ref{sec:coefficient} constructs $A$ from the equations
$x u_{i+1}=u_i^2+z^2v_{i+1}$. At a finite stage we measure the
torsion in a matrix cokernel killed by powers of both $x$ and $u_i$.
The exponent of $x$ needed to kill this torsion decreases until it
reaches zero. From that stage on every relation on the matrix is
generated by earlier relations. This argument proves stable coherence
despite the lack of flatness of the transition maps.

Section~\ref{sec:equations} computes the equations of the point
$(s,t)$. We determine both the successive colon ideals and the
equations available in each bounded degree. We then identify the
corresponding relations on the three generators in Theorem~\ref{thm:main}
and determine the entire locus of failure of coherence.

\section{Coherence over a pullback}\label{sec:criterion}

We prove \eqref{eq:intro} by reducing modules of relations modulo the
common ideal of a pullback. The reduction formula will also describe
the relations in the counterexample. We end the section with the
one-variable case and an explanation of the special role of ideals
with two generators.

\subsection{Finite presentations and reduction of kernels}
A module $M$ over $B$ is \emph{finitely presented} if there is an
exact sequence $B^a\to B^b\to M\to0$ with $a,b$ finite. For a list
$\mathbf f=(f_1,\ldots,f_r)$ in $B$, its module of relations, denoted
$\Syz_B(\mathbf f)$, is the kernel of the row map $B^r\to B$.
A finitely generated module is finitely presented exactly when the
kernel of any surjection onto it from a finite free module is finitely
generated. Coherence is equivalent to finite generation of the kernel
of every matrix between finite free modules. Over a coherent ring
any finitely generated submodule of a finitely presented module is
finitely presented. We use also that localization and quotient by a
finitely generated ideal preserve coherence. For these facts see
\cite[Chapter~2]{Glaz} and \cite[Tags \tagref{0517} and \tagref{05CU}]{Stacks}.

The first lemma passes from the contractions of prime ideals to the
contractions of submodules. The Noetherian hypothesis is needed only
on the localization.

\begin{lemma}\label{lem:prime}
Let $B$ be a coherent domain and let $C$ be a Noetherian localization
of $B$. Suppose $\qq\cap B$ is finitely generated for every prime
$\qq$ of $C$. Then every finitely generated $B$-submodule of a
finitely generated $C$-module is finitely presented over $B$.
In particular, $L\cap B^r$ is finitely generated over $B$ for every
$C$-submodule $L\subseteq C^r$ and every finite $r$.
\end{lemma}

\begin{proof}
For $C/\qq$, multiplication by a common denominator carries a given
finitely generated $B$-submodule isomorphically into $B/(\qq\cap B)$.
Indeed, $C/\qq$ is a localization of this domain, and the denominator
is a unit in $C/\qq$. The module $B/(\qq\cap B)$ is finitely presented
over $B$, so coherence proves the claim for $C/\qq$.

Now let $N$ be a finitely generated $C$-module. It has a finite
filtration with factors $C/\qq$ for prime ideals $\qq$ of $C$
\cite[Tag \tagref{00L0}]{Stacks}. To justify induction on its length,
consider an exact sequence $0\to N'\to N\to N''\to0$ and assume the
claim for $N'$ and $N''$. If $M\subseteq N$ is finitely generated over
$B$, its image $M''$ in $N''$ is finitely presented. Choose a finite
free surjection $B^b\to M$. The kernel of the composite $B^b\to M''$
is finitely generated and maps onto $M\cap N'$. Thus $M\cap N'$ is
finitely generated and hence finitely presented by the assertion for
$N'$. The exact sequence with end terms $M\cap N'$ and $M''$ gives
a finite presentation of $M$, since finitely presented modules are
closed under extensions \cite[Tag \tagref{0517}]{Stacks}.

Finally, the image of $B^r$ in $C^r/L$ is a finitely generated
$B$-submodule, so it is finitely presented. Its presentation by $B^r$
has kernel $L\cap B^r$, proving the last assertion.
\end{proof}

For a domain $D$, write $K=\Frac(D)$, $V=K[w]_{(w)}$ and $R_D=D+wV$.
The ring $V$ is a discrete valuation ring, with residue map
$V\to K$ given by evaluation at $w=0$. The inverse image of $D$ is
$R_D$. Equivalently, $R_D$ is obtained from $D+wK[w]$ by inverting
all polynomials with constant term one, since a denominator in $V$
can always be normalized to have that constant term.

The next lemma distinguishes the reduction of a kernel from the
kernel of a reduced matrix. It is the former that controls finite
generation.

\begin{lemma}\label{lem:reduction}
Let $D$ be a domain, $K=\Frac(D)$, $V=K[w]_{(w)}$, and $n\geq0$.
Set $B=D^{[n]}$, $C=K^{[n]}$, $E=V^{[n]}$, $W=wE$ and
$S=B+W=R_D^{[n]}$. Let $\pi:E\to C$ be reduction modulo $W$.
For a finite matrix $F$ over $S$ with $r$ columns, put
$L=\ker_E F$ and $H=\ker_S F$. Then reduction induces an isomorphism
of $B$-modules
\begin{equation}\label{eq:reduction}
                H/WH \ \simeq\ \pi(L)\cap B^r .
\end{equation}
Moreover, $H$ is finitely generated over $S$ if and only if the
right side is finitely generated over $B$.
\end{lemma}

\begin{proof}
A lift in $L$ of a vector of $\pi(L)\cap B^r$ lies in $S^r$, so it
belongs to $H$. The kernel of reduction on $H$ equals $L\cap wE^r=wL$.
Indeed, $F(wb)=0$ in a free $E$-module implies $Fb=0$ by cancellation
of $w$.

Since $E$ is Noetherian, choose generators $\ell_1,\ldots,\ell_q$
of $L$ over $E$. Some $0\ne d\in D$ clears the denominators of all
coefficients in the polynomial vectors $\pi(\ell_j)$. Thus
$d\ell_j\in H$. For arbitrary $e_j\in E$,
\[
 w\sum_{j=1}^q e_j\ell_j
     =\sum_{j=1}^q (we_j/d)(d\ell_j),\qquad we_j/d\in W .
\]
This proves $wL\subseteq WH$, and the reverse inclusion follows
from $H\subseteq L$. The displayed identity also puts $WH$ in the
$S$-span of the finitely many $d\ell_j$. Hence, if the right side
of \eqref{eq:reduction} is finitely generated, lifts of its generators
together with the $d\ell_j$ generate $H$. The converse follows by
reduction. No finiteness assumption on $W$ as an $S$-module is needed.
\end{proof}

\subsection{The criterion and the number of variables}
To detect the contraction of an ideal over the field, we add $w$
as one more entry of a row. This gives the necessary condition in
the criterion. Lemmas~\ref{lem:prime} and \ref{lem:reduction} give
the converse for all matrices.

\begin{theorem}\label{thm:criterion}
Let $D$ be a domain with fraction field $K$, let $w$ be an
indeterminate, and let $n\geq0$. For $R_D=D+wK[w]_{(w)}$ the
following conditions are equivalent.
\begin{enumerate}
\item $R_D^{[n]}$ is coherent.
\item $D^{[n]}$ is coherent and $I\cap D^{[n]}$ is finitely generated
for every ideal $I$ of $K^{[n]}$.
\item $D^{[n]}$ is coherent and every upper to zero in $D^{[n]}$
is finitely generated.
\end{enumerate}
\end{theorem}

\begin{proof}
Use $B,C,E,W,S$ and $\pi$ as in Lemma~\ref{lem:reduction}.

\stage{From (1) to (2).}
For a matrix over $B$, its kernel over $S$ reduces onto its kernel
over $B$, since a solution over $B$ is itself a lift. Thus $B$ is
coherent. Given $I\subseteq C$, choose $f_1,\ldots,f_r\in B$
generating $I$ over $C$. This is possible by the Hilbert basis theorem
and by clearing denominators in $K$. There is a surjection
\begin{equation}\label{eq:surj}
 \Syz_S(f_1,\ldots,f_r,w)\longrightarrow I\cap B,\qquad
 (a_1,\ldots,a_r,b)\longmapsto\pi(b).
\end{equation}
In fact, writing $a_i=\pi(a_i)+wc_i$ with $c_i\in E$ first gives
$\sum_i\pi(a_i)f_i=0$ by reduction. Subtraction and cancellation
of $w$ then give $b=-\sum_i c_i f_i$. Conversely, for
$h=\sum_i d_i f_i\in B$ with $d_i\in C$, the vector
$(-wd_1,\ldots,-wd_r,h)$ lifts $h$. Since $S$ acts on the target
through $B$, finite generation of the source proves (2).

\stage{From (2) to (3).}
The ring $C$ is the localization of $B$ at $D\setminus\{0\}$.
Every upper to zero is therefore the contraction of a prime of $C$.

\stage{From (3) to (1).}
All primes of $C$ contract to finitely generated ideals of $B$,
including the zero prime. Given a finite matrix over $S$ with $r$
columns, let $L$ be its kernel over $E$. Since $\pi$ maps $E$ onto
$C$, the image $\pi(L)$ is a $C$-submodule of $C^r$. Apply
Lemma~\ref{lem:prime} to this submodule, then
Lemma~\ref{lem:reduction} to the matrix. Its kernel over $S$ is
finitely generated, as required.
\end{proof}

Let $\cU_n(D)$ denote the assertion that all uppers to zero in
$D^{[n]}$ are finitely generated.
The subscript $\infty$ denotes the conjunction for all finite $n$.
The diagram records the criterion when $D$ is stably coherent.
The horizontal arrows are equivalences. Each downward arrow is an
implication.

\begin{center}
\begin{tikzpicture}[x=1cm,y=1cm,>=Stealth,
  box/.style={draw=black!50,rounded corners=2pt,minimum width=4.45cm,
    minimum height=.74cm,font=\small,fill=black!3},
  sy/.style={line width=.6pt,shorten <=2pt,shorten >=2pt}]
\node[box] (a) at (0,0) {$R_D$ is stably coherent};
\node[box] (b) at (6.1,0) {$\cU_\infty(D)$};
\node[box] (c) at (0,-1.36) {$R_D[X,Y]$ is coherent};
\node[box] (d) at (6.1,-1.36) {$\cU_2(D)$};
\node[box] (e) at (0,-2.72) {$R_D[T]$ is coherent};
\node[box] (f) at (6.1,-2.72) {$\cU_1(D)$};
\draw[sy,<->] (a)--(b);
\draw[sy,<->] (c)--(d);
\draw[sy,<->] (e)--(f);
\draw[sy,->] (a)--(c);
\draw[sy,->] (c)--(e);
\draw[sy,->] (b)--(d);
\draw[sy,->] (d)--(f);
\end{tikzpicture}
\end{center}

On the left, setting variables equal to zero gives quotients by
finitely generated ideals. On the right, extend an upper to a polynomial
ring in more variables and evaluate the extra variables at zero to
recover its generators. The domain $A$ of Theorem~\ref{thm:upper}
will show that neither arrow from the middle row to the bottom row
can be reversed in general.

The following consequence explains why a UFD provides a useful base.

\begin{corollary}\label{cor:one}
Let $D$ be a UFD, $K=\Frac(D)$ and $R_D=D+wK[w]_{(w)}$.
Then $R_D[T]$ is coherent if and only if $D[T]$ is coherent.
\end{corollary}
\begin{proof}
A nonzero prime of the principal ideal domain $K[T]$ admits a
generator $h\in D[T]$ whose coefficients have greatest common divisor
one. Gauss's lemma gives $hK[T]\cap D[T]=hD[T]$. Thus $\cU_1(D)$
holds and Theorem~\ref{thm:criterion} applies.
\end{proof}

For comparison, a Noetherian base removes the contraction condition
in every number of variables, even when the pullback is non-Noetherian.

\begin{example}\label{ex:noeth}
Take $D=k[a]_{(a)}$ for a field $k$ and an indeterminate $a$. Then
$R_D=D+w k(a)[w]_{(w)}$ is stably coherent by
Theorem~\ref{thm:criterion}, since each $D^{[n]}$ is Noetherian.
The ideals $(w/a^j)R_D$, $j\geq0$, form a strictly ascending chain.
Equality at one step would give $1/a\in R_D$ by cancellation, contrary
to its residue. Thus stable coherence here does not force Noetherianity.
\end{example}

\subsection{Two generators}
The GCD assertion for the classical construction is due to Costa, Mott
and Zafrullah \cite[Corollary~1.3]{CMZ}. For a factorial base, the
following direct argument controls relations in every number of
variables and will establish minimality of the example.

\begin{proposition}\label{prop:pairs}
Let $D$ be a UFD with fraction field $K$, set $R_D=D+wK[w]_{(w)}$,
and let $n\geq0$. Then $R_D^{[n]}$ is a GCD domain, and each of its
ideals generated by at most two elements is finitely presented.
\end{proposition}

\begin{proof}
Use the rings of Lemma~\ref{lem:reduction}. Let $a,b\in S$ be
nonzero. The ring $E$ is a UFD, being a polynomial ring over a
discrete valuation ring \cite[Tag \tagref{0BC1}]{Stacks}. Dividing
$a,b$ by their gcd in $E$ shows that $\Syz_E(a,b)=E\ell$ for a vector
$\ell$ with relatively prime entries. Thus $\pi(\ell)\ne0$, as otherwise
$w$ would divide both entries. Multiply $\ell$ by a scalar in $K^\times$
so that all coefficients of the two entries of $\pi(\ell)$ are in $D$
and have joint gcd one. This changes neither $E\ell$ nor the coprimality
over $E$, and now $\ell\in S^2$.

Suppose $e\ell\in S^2$ with $e\in E$. Write $\pi(e)=p/d$ with
$p\in B$ and $0\ne d\in D$, cancelling every prime factor of $d$
common to all coefficients of $p$. If a prime of $D$ divides $d$,
reduction modulo that prime gives a nonzero polynomial $\bar p$ and
at least one nonzero entry of the reduced vector $\pi(\ell)$. Their
product cannot vanish over the residue domain, contrary to
$p\pi(\ell)\in dB^2$. Hence $\pi(e)\in B$, so $e\in S$. This proves
$\Syz_S(a,b)=S\ell$ and gives finite presentation. The cases where
one generator is zero are immediate.

Finally, $(r,s)\mapsto ar$ identifies this syzygy module with
$aS\cap bS$. If $l$ generates that intersection, $ab/l$ is a common
divisor of $a,b$. For any common divisor $c$, the element $ab/c$
belongs to the intersection, so $c$ divides $ab/l$. Thus $ab/l$
is a gcd.
\end{proof}

\section{A stably coherent local factorial domain}\label{sec:coefficient}

We now construct the coefficient domain. The finite stages admit two
useful descriptions. Monic equations give freeness, while inversion of
one element gives polynomial rings. Neither observation alone controls
relations at the limit. We prove that each fixed matrix acquires all
its necessary relations at a finite stage, and then determine the
dimension and localizations of the resulting domain.

\subsection{The finite stages}
Fix a field $k$ of arbitrary characteristic. Start with the polynomial
ring $B_0=k[x,z,u_0]$. At each step adjoin two new indeterminates and
impose one equation, as follows.
\begin{equation}\label{eq:tower}
 B_{i+1}=B_i[u_{i+1},v_{i+1}]/
          (xu_{i+1}-u_i^2-z^2v_{i+1})\qquad(i\geq0).
\end{equation}
We use the same letters for the residue classes. Write
$B=\varinjlim B_i$.

For each $n$, start instead with $k[x,z,v_1,\ldots,v_n,u_n]$
and adjoin $u_{n-1},\ldots,u_0$ in descending order. The equation for
each adjoining step is monic quadratic in the new variable. Division
by these monic polynomials makes $B_n$ free over the indicated
polynomial ring, with basis the squarefree monomials in
$u_0,\ldots,u_{n-1}$, including $1$. In particular $x$ acts injectively.
Upon inverting $x$, one can solve successively for $u_1,\ldots,u_n$,
so
\begin{equation}\label{eq:inversion}
       B_n[1/x]=k[x,x^{-1},z,u_0,v_1,\ldots,v_n].
\end{equation}
The maps on these localizations are the usual inclusions. Since
$B_n$ embeds in its localization, it is a domain and the transition
maps are injective. Thus $B$ is their increasing union.

The first step illustrates why we need a separate argument for the
coherence of this union.

\begin{example}\label{ex:flat}
On $B_0/(x,z^2)$ multiplication by $u_0^2$ is injective, as this is
a polynomial ring in $u_0$ over $k[z]/(z^2)$. After tensoring with
$B_1$, that map is zero since $u_0^2=xu_1-z^2v_1$. The new module
is nonzero, as can be seen by setting all the variables equal to zero.
Thus the map $B_0\to B_1$ is not flat.
\end{example}

\subsection{A decreasing exponent for each matrix}
For elements $x,u$ of a ring $D$ and a $D$-module $M$, let
$H_{x,u}(M)$ consist of the elements killed by some positive power
of $x$ and by some positive power of $u$. Equivalently, this is the
kernel of the map $M\to M[1/x]\oplus M[1/u]$. For indeterminates
$U,V$, write $M[U,V]=M\otimes_D D[U,V]$.

The next lemma explains the choice of \eqref{eq:tower}. The first
assertion gives injectivity once the torsion disappears. The second
provides a bound on the number of steps needed for it to disappear.

\begin{lemma}\label{lem:torsion}
Let $D$ be a ring, $x,z,u\in D$, and $M$ a $D$-module. For independent
indeterminates $U,V$ put $f=u^2+z^2V$, $g=xU-f$, and
$M'=M[U,V]/gM[U,V]$. Write $H=H_{x,u}(M)$.
\begin{enumerate}
\item If $H=0$, multiplication by $g$ on $M[U,V]$ is injective.
\item Each element of $H_{x,U}(M')$ is represented by $xq$ for
some $q\in H[V]$. In particular, for every integer $e\geq0$,
\[
          x^e H=0\quad\Longrightarrow\quad
          x^{\max\{e-1,0\}}H_{x,U}(M')=0 .
\]
\end{enumerate}
\end{lemma}

\begin{proof}
\stage{Injectivity after localization.}
After inverting $x$, the leading coefficient of $g$ in $U$ is a unit,
so multiplication by $g$ is injective. After inverting $u$, multiplication
by $f$ on $M[1/u][V]$ is injective. Indeed, the lowest nonzero
coefficient of a polynomial vector is multiplied by $u^2$ in the same
degree of its product with $f$. Looking next at the lowest degree in
$U$ shows that $g$ also acts injectively after inverting $u$, since
its constant coefficient in $U$ is $-f$. Consequently every coefficient
of a vector killed by $g$ lies in $H$. This proves (1).

\stage{Lifting a torsion element.}
Let the class $[p]\in M'$ be killed by $x^a$ and $U^b$, with $a,b\geq1$.
The second condition supplies a polynomial vector multiplying $g$.
Separating its terms below degree $b$ in $U$, write
\[
 U^b p=g\bigl(q_0+q_1U+\cdots+q_{b-1}U^{b-1}+U^b h\bigr),
 \qquad q_j\in M[V],\quad h\in M[U,V].
\]
The coefficients below degree $b$ on the right must vanish. Thus
$fq_0=0$ and $fq_j=xq_{j-1}$ for $1\leq j<b$. Successive
substitution gives $f^bq_{b-1}=0$. The terms of degree at least $b$
give $U^b p=U^b(xq_{b-1}+gh)$. Multiplication by $U^b$ on a
polynomial module is injective over any ring, so $[p]=[xq_{b-1}]$.

\stage{The two annihilators.}
Injectivity of $f$ after inverting $u$ gives $q_{b-1}=0$ in
$M[1/u][V]$. After inverting $x$, evaluation at $U=f/x$ identifies
$M'[1/x]$ with $M[1/x][V]$. To see this, divide by the monic linear
polynomial $U-f/x$ in the localized polynomial module. Its remainder
is exactly the evaluation. Since $x^a[p]=0$, the representative
$xq_{b-1}$ vanishes under this identification. It follows that
$q_{b-1}=0$ in $M[1/x][V]$ as well. Each coefficient of $q_{b-1}$
therefore belongs to $H$. If $e\geq1$, multiplication of $[xq_{b-1}]$
by $x^{e-1}$ gives zero. If $e=0$, then $H=0$ and the representative
is already zero.
\end{proof}

The drop of one in the exponent can occur with equality.

\begin{example}\label{ex:drop}
Let $D=k[x,z,u]$, $M=D/(z,u,x^e)$ and $e\geq2$. Here $H_{x,u}(M)=M$
has least annihilating exponent $e$ for $x$. The module in
Lemma~\ref{lem:torsion} becomes $M'=k[x,U,V]/(x^e,xU)$.
Its class of $x$ belongs to $H_{x,U}(M')$ and is not killed by
$x^{e-2}$, since $x^{e-1}$ survives at $U=V=0$. Thus the new least
exponent is exactly $e-1$.
\end{example}

We apply the estimate to the cokernel of a matrix. This identifies
the precise point in the argument at which Noetherianity of a finite
stage is used.

\begin{proposition}\label{prop:stable}
Let $k$ be a field and $B=\bigcup_{i\geq0}B_i$ the union defined
by \eqref{eq:tower}. For each $n\geq0$ the ring $B^{[n]}$ is coherent.
More precisely, let $F$ be a finite matrix over $D_m=B_m^{[n]}$ and put
$D_i=B_i^{[n]}$ and $M_i=\coker(F:D_i^r\to D_i^s)$ for $i\geq m$.
If $e\geq0$ and $x^eH_{x,u_m}(M_m)=0$, then the relations on $F$ over
$B^{[n]}$ are generated by the relations over $D_{m+e}$.
\end{proposition}

\begin{proof}
Every finite matrix over $B^{[n]}$ is defined over some $D_m$.
Since $D_m$ is Noetherian, its finite module $M_m$ has finitely
generated submodule $H_{x,u_m}(M_m)$. Taking the maximum of the
exponents killing a finite generating set gives such an $e$, with
$e=0$ allowed when this submodule is zero.

\stage{Vanishing after finitely many steps.}
Right exactness of tensor product gives
$M_{i+1}=M_i[U,V]/g_iM_i[U,V]$ with $U=u_{i+1}$, $V=v_{i+1}$
and $g_i=xU-u_i^2-z^2V$. These two variables are indeterminates
over $D_i$ before the quotient is taken. Lemma~\ref{lem:torsion}(2)
gives by induction $x^{\max\{e-j,0\}}H_{x,u_{m+j}}(M_{m+j})=0$
for every $j\geq0$. Thus multiplication by $g_i$ on $M_i[U,V]$ is
injective whenever $i\geq m+e$, by part (1) of the lemma.

\stage{Lifting relations.}
For such an $i$, lift a vector of $\ker_{D_{i+1}}F$ to a vector
$a\in D_i[U,V]^r$. Then $Fa=g_i b$ for some $b\in D_i[U,V]^s$.
The class of $b$ in $M_i[U,V]$ is killed by $g_i$, so it is zero.
Write $b=Fc$. Now $a-g_i c$ lifts the same vector and satisfies
$F(a-g_i c)=0$ before taking the quotient. As $F$ has entries in
$D_i$, the coefficient of each monomial in $U,V$ in this lift
belongs to $\ker_{D_i}F$. We have proved
\[
        \ker_{D_{i+1}}F=D_{i+1}\cdot\ker_{D_i}F
                 \qquad(i\geq m+e).
\]
Every relation over the union occurs at a finite stage, since the
maps are injective and each vector has finitely many entries.
Iteration gives the asserted generation. The kernel at stage $m+e$
is finite over the Noetherian ring $D_{m+e}$, proving coherence.
\end{proof}

\subsection{The local domain}
Let $\pp=(x,z,u_0,u_1,\ldots)B$, $A=B_{\pp}$ and $\mm=\pp A$.
Since $B/\pp=k[v_1,v_2,\ldots]$, the residue field of $A$ is
$F_0=k(v_1,v_2,\ldots)$, which also embeds as a subfield of $A$.
Equation~\eqref{eq:inversion} gives $K=\Frac(A)=F_0(x,z,u_0)$.
We have passed to $F_0$ only after proving stable coherence with
the $v_i$ adjoined successively.

We need factoriality to control contractions in one variable and the
localizations of $A$ to locate the failure in two variables.

\begin{proposition}\label{prop:local}
For any field $k$, let $B$ be defined by \eqref{eq:tower} and
$A=B_{\pp}$ for $\pp=(x,z,u_0,u_1,\ldots)B$. Then $A$ is a
three-dimensional stably coherent local UFD. The elements $x$ and $z$
are nonassociate primes of $A$. Every localization $A_{\qq}$ at a
nonmaximal prime $\qq$ is Noetherian.
\end{proposition}

\begin{proof}
Stable coherence follows from Proposition~\ref{prop:stable} since
localization commutes with polynomial extension.

\stage{Primality.}
Modulo $x$, the equations become $u_i^2+z^2v_{i+1}=0$. The quotient
$B/xB$ is free over $k[z,v_1,v_2,\ldots]$ on the squarefree monomials
in the $u_i$, since each equation is monic in its own $u_i$.
Every finite set of monomials is covered by a finite such presentation.
Thus $z$ acts injectively. Inverting $z$ eliminates all the $v_{i+1}$
and gives $k[z,z^{-1},u_0,u_1,\ldots]$, a domain. This proves that
$x$ is prime and $z\notin xB$. Modulo $z$ the freeness at each finite
stage shows that $x$ still acts injectively. Inverting $x$ there
gives a domain by \eqref{eq:inversion}, so $zB$ is prime too. Both
primes are contained in $\pp$ and remain distinct after localization.

\stage{Factoriality.}
We give the localization argument explicitly, in view of the
factorization hypothesis in Nagata's criterion
\cite[Tag \tagref{0AFU}]{Stacks}. Give $x,z,u_i$ degree one and $v_j$
degree zero. The equations are homogeneous, so the nonnegative grading
implies $\bigcap_{r\geq1}x^r B=0$. The ring $B[1/x]$ is factorial by
\eqref{eq:inversion}. Indeed its elements use only finitely many
indeterminates, and prime factors remain prime upon adjoining more
indeterminates.

Represent any prime element of $B[1/x]$, up to a unit, by
$p\in B\setminus xB$. This is possible by clearing denominators and
removing powers of $x$, a process which terminates by the intersection
just proved. If $x^r b=pc$ in $B$, primality of $x$ and $x\nmid p$
give $x^r\mid c$ by induction. Hence $pB[1/x]\cap B=pB$, so $p$ is
prime in $B$. Every unit of $B[1/x]$ is a unit of $B$ times an integral
power of $x$, since any divisor of a power of a prime is associated to
a power of that prime. Factoring a nonzero element of $B$ in $B[1/x]$
therefore expresses it as a unit of $B$ times a product of such $p$
and a power of $x$. The exponent cannot be negative, as the product
of the $p$ is outside $xB$. This gives factorization into primes in
$B$, and localization gives the assertion for $A$.

\stage{Dimension.}
The ideal $\mathfrak a=(z,u_0,u_1,\ldots)B$ is prime since
$B/\mathfrak a=k[x,v_1,v_2,\ldots]$. We obtain
$(0)\subsetneq zA\subsetneq\mathfrak a A\subsetneq\mm$.
Indeed $u_0$ survives modulo $z$ after inverting $x$, and
$x\notin\mathfrak a$. For the reverse inequality use
$\dim A\leq\trdeg_{F_0}K=3$. To recall this bound for an arbitrary
domain containing a field, take algebraically independent elements in
its quotient by a nonzero prime, lift them, and adjoin any nonzero
element of the prime. The resulting family is algebraically independent.
In a proposed relation cancel the lowest power of the extra element
and reduce modulo the prime. This contradicts independence in the
quotient. Iteration along a prime chain gives the bound.

\stage{Localizations away from $\mm$.}
If $x\notin\qq$, then $A_{\qq}$ is a localization of
$F_0[x,x^{-1},z,u_0]$ by \eqref{eq:inversion}. Suppose instead that
$x\in\qq\subsetneq\mm$. Then $z\notin\qq$, since $(x,z)$ has radical
$\mm$ by \eqref{eq:tower}. First invert the nonzero elements of
$k[v_1,v_2,\ldots]$ in $B/xB$. The resulting domain is integral over
$F_0[z]$ by the monic equations for the $u_i$. The prime corresponding
to $\qq/xA$ contracts in $F_0[z]$ to a prime contained in $(z)$ and
avoiding $z$, hence to zero. Inverting all nonzero elements of $F_0[z]$
now gives a domain integral over a field, hence a field. The prime
must be zero, so $\qq=xA$. In the UFD $A$ every nonzero element of
$A_{xA}$ is a unit times a nonnegative power of $x$. This makes
$A_{xA}$ a discrete valuation ring, completing the proof.
\end{proof}

\section{Equations of a point and failure of coherence}\label{sec:equations}

We first compute an evaluation ideal and its successive divisions by
$x$. We then compare the number of such divisions with the degrees
of its equations. Two changes of base give one-variable uppers to
zero, and reduction of a three-term row over the pullback completes
the proof of Theorem~\ref{thm:main}.

\subsection{The evaluation ideal and its saturation}
Use the local domain $(A,\mm)$ of Proposition~\ref{prop:local} with
$K=F_0(x,z,u_0)$. Put $s=z/x$ and $t=u_0/x$. In $A[X,Y]$ define
\begin{equation}\label{eq:polynomials}
 P_0=Y,\qquad P_{i+1}=P_i^2+v_{i+1}X^2,\qquad
 f=xX-z,\qquad g_i=xP_i-u_i .
\end{equation}
Dividing \eqref{eq:tower} by $x^2$ shows by induction that
$P_i(s,t)=u_i/x$. The first new equation $g_1=x(Y^2+v_1X^2)-u_1$
satisfies $xg_1=(xY+u_0)g_0+v_1(xX+z)f$. More generally,
\begin{equation}\label{eq:recurrence}
             xg_{i+1}=(xP_i+u_i)g_i+v_{i+1}(xX+z)f .
\end{equation}
For an ideal $I$ and an element $x$, write
$(I:x^n)=\{h\mid x^nh\in I\}$ and
$(I:x^\infty)=\bigcup_{n\geq0}(I:x^n)$. The latter ideal is the
\emph{saturation} of $I$ with respect to $x$.

The recurrence gives one inclusion in the next computation. Cancelling
$x$ in a suitable intermediate ring will give equality.

\begin{proposition}\label{prop:colon}
Let $k$ be a field, let $A=B_{(x,z,u_0,u_1,\ldots)}$ be constructed
from \eqref{eq:tower}, and use \eqref{eq:polynomials}. For $n\geq0$
put $J_n=(f,g_0,\ldots,g_n)A[X,Y]$. The kernel $J$ of the evaluation
map $A[X,Y]\to\Frac(A)$ at $(z/x,u_0/x)$ satisfies
\begin{equation}\label{eq:colon}
        J_n=(J_0:x^n),\qquad
        J=(J_0:x^\infty)=\bigcup_{n\geq0}J_n .
\end{equation}
Moreover, $J/\mm J$ is free over $(A/\mm)[X,Y]$ with basis the
classes of $f,g_0,g_1,\ldots$, where $\mm=(x,z,u_0,u_1,\ldots)A$.
In particular $J_n\subsetneq J_{n+1}$ for every $n$.
\end{proposition}

\begin{proof}
\stage{Evaluation.}
After inverting $x$, the ideal $J_0$ is generated by $X-s$ and
$Y-t$. Both coordinates are in $A[1/x]$, which embeds in $K$.
Thus $J$ is the contraction of $J_0A[1/x][X,Y]$. Clearing powers
of $x$ gives $J=(J_0:x^\infty)$. The image is a domain containing
$A$, so $J$ is prime and $J\cap A=0$.

\stage{One division by $x$.}
Work first in $B[X,Y]$ and write $\widetilde J_n=(f,g_0,\ldots,g_n)$
there. Modulo this ideal we may substitute $z=xX$ and
$u_j=xP_j$ for $0\leq j\leq n$. The defining equations of $B$ with
index $i<n$ become identities. The one with index $n$ becomes
$x(u_{n+1}-xP_{n+1})=0$. Set
\[
 C_n=\frac{k[v_1,v_2,\ldots,x,X,Y,u_{n+1},u_{n+2},\ldots]}
 {(xu_{j+1}-u_j^2-x^2X^2v_{j+1}\mid j\geq n+1)} .
\]
The substitutions, with inverse induced by the remaining generators,
give $B[X,Y]/\widetilde J_n\simeq C_n/(xg_{n+1})$.

Multiplication by $x$ on $C_n$ is injective. In fact, truncate at
$u_N$ for $N\geq n+1$ and keep the equations with $n+1\leq j<N$.
Adjoining $u_{N-1},\ldots,u_{n+1}$ in descending order gives a free
module over $k[v_1,v_2,\ldots,x,X,Y,u_N]$ by the monic quadratic
equations. Thus $x$ is regular at each truncation. If a product by
$x$ vanishes in the limit, it vanishes at some finite stage, where
$x$ can be cancelled. It follows that the annihilator of $x$ in
$C_n/(xg_{n+1})$ is generated by the class of $g_{n+1}$. Consequently
$(\widetilde J_n:x)=\widetilde J_{n+1}$. Localization at
$B\setminus\pp$ commutes with this colon by a single element since
a denominator can be cleared from the condition $xh\in J_n$.
Hence $(J_n:x)=J_{n+1}$, and induction proves \eqref{eq:colon}.

\stage{Independence over the residue polynomial ring.}
Let $F_0=A/\mm=k(v_1,v_2,\ldots)$. For each $j\geq0$ define a map to
$F_0[\epsilon]/(\epsilon^2)$ by fixing $k$ and the $v_i$, sending $u_j$
to $\epsilon$ and sending $x,z$ and all other $u_i$ to zero. Define one
more map by sending $z$ to $\epsilon$ and $x$ and every $u_i$ to zero.
All equations hold because their terms are quadratic in $x,z,u_i$.
Every element outside $\pp$ has nonzero constant term under each map,
so the maps extend to $A$. Extend them further by leaving $X,Y$
as indeterminates.

Each map kills $\mm J$, since both $\mm$ and $J$ map into $(\epsilon)$.
The map indexed by $j$ sends $g_j$ to $-\epsilon$ and all other
displayed generators to zero. The last map does the same for $f$.
In a finite linear combination belonging to $\mm J$, the coefficient
of $\epsilon$ in each image is therefore the negative of the
corresponding coefficient reduced modulo $\mm$. All these reduced
coefficients must vanish. This proves independence, and
\eqref{eq:colon} proves generation.
\end{proof}

It follows that $x^ng_n\in J_0$ but $x^{n-1}g_n\notin J_0$ for
$n\geq1$. In particular, even though $A[X,Y]$ is coherent and
each $J_n$ is finitely generated, the saturation is not finitely
generated. Its extension to $K[X,Y]$ is the height-two maximal ideal
$(X-s,Y-t)$.

\subsection{Degree bounds for the equations}
The equations $g_i$ have total degree $2^i$, but one can lower the
degree needed to pass from $J_{i-1}$ to $J_i$. The next calculation
gives the exact threshold. Total degree here refers only to $X,Y$.

\begin{proposition}\label{prop:degree}
For the domain $A$ and ideals $J,J_n$ of Proposition~\ref{prop:colon},
let $J_{\langle d\rangle}$ be the ideal of $A[X,Y]$ generated by all
elements of $J$ of total degree at most $d$. For integers $n\geq1$
and $2^{n-1}\leq d<2^n$ one has $J_{\langle d\rangle}=J_n$.
\end{proposition}

\begin{proof}
\stage{Equations of smaller degree.}
For $i\geq1$ set
\[
 h_i=g_i-P_{i-1}g_{i-1}-v_iXf
       =u_{i-1}P_{i-1}+v_i zX-u_i .
\]
The polynomial $P_{i-1}$ is monic in $Y$ of degree $2^{i-1}$ and
has this same total degree, by \eqref{eq:polynomials}. Hence $h_i$
has degree $2^{i-1}$, and $f,g_0,h_1,\ldots,h_n$ generate $J_n$
by successive substitution. This gives $J_n\subseteq J_{\langle d\rangle}$.

\stage{Reduction of an arbitrary equation.}
Take $H\in J$ with $\deg_Y H<2^n$. A common denominator from
$B\setminus\pp$ is a unit in $A$ and does not raise the $Y$-degree,
so assume $H\in B[X,Y]$. Modulo $J_n$ substitute $z=xX$ and replace
each square $u_i^2$ by $xu_{i+1}-x^2X^2v_{i+1}$. This terminates
because each replacement lowers the number of $u$-factors in a
monomial. The resulting monomials are squarefree in the $u_i$ and
their coefficients still have $Y$-degree less than $2^n$.

Next substitute $u_i=xP_i$ for $i\leq n$. With $N=2^{n+1}$ we have
\[
        H\equiv\sum_T u_T R_T(x,X,Y)\pmod{J_n},
        \qquad u_T=\prod_{i\in T}u_i ,
\]
where the finite sum ranges over finite subsets of
$\{n+1,n+2,\ldots\}$ and $R_T\in F_0[x,X,Y]$. The total contribution
to the $Y$-degree from the replaced factors is at most
$1+2+\cdots+2^n=N-1$. Thus $\deg_Y R_T<2N$. A term using at most one
replaced factor has $Y$-degree at most $(2^n-1)+2^n=N-1$.
Consequently all coefficients of $Y^j$ with $j\geq N$ in $R_T$ are
divisible by $x^2$, because such terms require at least two replaced
factors.

\stage{Separation by degree.}
Divide each $R_T$ by the monic polynomial $P_{n+1}$ in $Y$, writing
$R_T=A_T+B_TP_{n+1}$ with both $Y$-degrees less than $N$. Division
modulo $x^2$ has zero quotient by the preceding bound, so $x^2$
divides $B_T$. By \eqref{eq:recurrence}, $x^2P_{n+1}\equiv xu_{n+1}$
modulo $J_n$. Use this congruence on the quotient terms and reduce
any repeated $u$-factors again. No $Y$-degree increases, and only
indices greater than $n$ occur. We get
$H\equiv\sum_T u_T C_T(x,X,Y)$ with $\deg_Y C_T<N$.

Since $H\in J$, evaluation gives the polynomial identity
\[
          \sum_T x^{|T|} C_T(x,X,Y)\prod_{i\in T}P_i(X,Y)=0
                       \quad\text{in }F_0[x,X,Y].
\]
Indeed $u_i=xP_i(s,t)$ in $K$, and $x,s,t$ are algebraically independent
over $F_0$ since they generate $F_0(x,z,u_0)$. The products of the
$P_i$ are monic in $Y$ with pairwise distinct degrees
$\sum_{i\in T}2^i$, all multiples of $N$. Thus the possible leading
degrees of the nonzero summands lie in disjoint intervals of length
$N$. A highest term cannot cancel. Every $C_T$ is zero, so $H\in J_n$.
This proves the opposite inclusion.
\end{proof}

In degree zero, $J_{\langle 0\rangle}=0$ since $J\cap A=0$.
The linear equations already generate $J_1$, since
$h_1=u_0Y+v_1zX-u_1$. The equation $h_2$ is genuinely new in degree
two. Degrees two and three generate the same ideal $J_2$, and the
next increase occurs at degree four.

\subsection{Two one-variable examples}
We finish the proof of the second main theorem in two ways. Adjoining
$s$ keeps the point $(s,t)$ in the original fraction field. Setting
$z=0$ instead gives a smaller local example whose equations are
monomials in the evaluation parameter.

\begin{proof}[Proof of Theorem~\ref{thm:upper}]
Take $A$ as in Proposition~\ref{prop:local}. Proposition~\ref{prop:colon}
proves (1). For (2), $x$ is prime in $A$ and does not divide $z$.
Hence $xX-z$ is primitive. Gauss's lemma gives
$A[s]\simeq A[X]/(xX-z)$. Every polynomial ring in finitely many
variables over $A[s]$ is a principal quotient of a coherent polynomial
ring over $A$, so $A[s]$ is stably coherent. Under the identification
$A[s][Y]=A[X,Y]/(f)$ the kernel of evaluation at $t$ is $J/(f)$.
A finite set of generators would lift, together with $f$, to a finite
set of generators of $J$, which is impossible.

For (3), $D=A/zA$ is a local domain by Proposition~\ref{prop:local}.
It is stably coherent by the same principal quotient argument.
The prime chain through $zA$ in the proof of that proposition gives
$\dim D\geq2$, and any chain in $D$ lifts to a chain above $zA$ in
$A$ to which $(0)$ can be prepended. Thus $\dim D=2$.

Write bars for the images in $D$ and let $\tau=\bar u_0/\bar x$.
The equations now read $\bar x\bar u_{i+1}=\bar u_i^2$, so
$\bar u_i=\bar x\tau^{2^i}$. Moreover $\Frac(D)=F_0(\bar x,\bar u_0)$
by \eqref{eq:inversion} modulo $z$. The elements $\bar x,\tau$ are
algebraically independent over $F_0$. We claim that
\begin{equation}\label{eq:dyadic}
 \ker\bigl(D[Y]\longrightarrow\Frac(D),\ Y\longmapsto\tau\bigr)
       =(\bar xY^{2^i}-\bar u_i\mid i\geq0).
\end{equation}
Before localization, imposing the equations on the right in
$(B/zB)[Y]$ eliminates all the $\bar u_i$ and leaves the polynomial
ring $k[v_1,v_2,\ldots,\bar x,Y]$. The defining relations reduce to
identities. This ring embeds in $\Frac(D)$ at $Y=\tau$, proving
\eqref{eq:dyadic} after localization. For each $j$, send $\bar u_j$
to $\epsilon$ in $F_0[\epsilon]/(\epsilon^2)$ and send $\bar x$ and
the other $\bar u_i$ to zero. These maps again extend to the localization.
They separate the equations in \eqref{eq:dyadic}, so no finite subset
generates the kernel. Any finite family of elements of the kernel
is contained in the ideal generated by a finite subset of these
equations. This proves (3).
\end{proof}

The following calculation checks explicitly why this example falls
outside the positive one-variable result for integrally closed
coherent domains \cite[Corollary~4.8]{GlazVasconcelos}.

\begin{example}\label{ex:nonnormal}
For the domain $D=A/zA$ just constructed, the fraction
$\eta=\bar u_0\bar u_1/\bar x$ satisfies $\eta^2=\bar u_1\bar u_2$,
so it is integral over $D$. But $\bar u_0\bar u_1$ survives modulo
$\bar xD$. In fact $D/\bar xD$ is the ring
$F_0[u_0,u_1,\ldots]/(u_i^2\mid i\geq0)$. Its squarefree monomials
are linearly independent, and any element with nonzero constant term
is a unit since its nonconstant part is nilpotent. Thus the localization
used to define $A$ imposes no additional relations here. It follows
that $\eta\notin D$.
\end{example}

\subsection{Relations over the pullback}
Return to $A$ and put $V=K[w]_{(w)}$, $R=A+wV$ and $S=R[X,Y]$.
We now compute the reduction of the relation module itself. This will
give a single witness to failure at every prime over the closed point.

\begin{proposition}\label{prop:relations}
Let $(A,\mm)$ be the UFD of Proposition~\ref{prop:local} with
$F_0=A/\mm$ and $K=\Frac(A)$. Put $R=A+wK[w]_{(w)}$ and
$\nn=\mm+wK[w]_{(w)}$.
In $S=R[X,Y]$ put $H=\Syz_S(f,g_0,w)$ with
$f=xX-z$, $g_0=xY-u_0$. Let $J$ be the evaluation ideal of
Proposition~\ref{prop:colon}. Then $H$ has a countably infinite
minimal generating family, and
as a module over $S/\nn S=F_0[X,Y]$ one has
\begin{equation}\label{eq:fiber}
             H/\nn H \ \simeq\ F_0[X,Y]\oplus J/\mm J .
\end{equation}
In particular this module is free of countably infinite rank.
\end{proposition}

\begin{proof}
Write $B'=A[X,Y]$, $C=K[X,Y]$, $E=V[X,Y]$ and $W=wE$.
Let $L=\Syz_E(f,g_0,w)$ and use $\pi:E\to C$ for reduction.
We first compute the image of $L$. Reduction of
$af+bg_0+cw=0$ gives $\pi(a)f+\pi(b)g_0=0$.
Subtracting this last equation and dividing by $w$ shows
$\pi(c)\in (f,g_0)C$, as in \eqref{eq:surj}. The first two entries
of the reduced vector are a multiple of $(g_0,-f)$ over $C$, because
$f,g_0$ are relatively prime there. Conversely every such multiple
lifts with last entry zero, and for $h=af+bg_0$ with $a,b\in C$
the relation $(-wa,-wb,h)$ reduces to $(0,0,h)$. Thus
\[
 \pi(L)=C(g_0,-f,0)\ \oplus\ (f,g_0)C(0,0,1).
\]

In $B'$ the pair $f,g_0$ is also relatively prime. Indeed $B'/(f)$
is the domain $A[s][Y]$, and the image of $g_0$ is nonzero there.
As $B'$ is a UFD, the solutions in $(B')^2$ to the reduced row are
precisely $B'(g_0,-f)$. The last coordinate contracts to
$(f,g_0)C\cap B'=J$, since $(f,g_0)C$ defines the $K$-point $(s,t)$.
Lemma~\ref{lem:reduction} now gives $H/WH\simeq B'\oplus J$.
Quotienting by the action of $\mm$ gives \eqref{eq:fiber}, because
$\nn S=\mm S+W$. Proposition~\ref{prop:colon} gives the asserted basis
of the second summand.

For explicit lifts, write $g_i=a_i f+b_i g_0$ with $a_i,b_i\in C$
for $i\geq1$. This is possible by \eqref{eq:recurrence} since $x$
is a unit of $C$. Take
\[
\begin{aligned}
 d&=(g_0,-f,0), & r&=(-w,0,f),\\
 r_0&=(0,-w,g_0), & r_i&=(-wa_i,-wb_i,g_i)\quad(i\geq1).
\end{aligned}
\]
All these vectors lie in $H$ and their images generate $H/WH$.
To see that they generate $H$, first observe that $d,r,r_0$ generate
$L$ over $E$. Indeed, from a relation in $L$ subtract a multiple of
$d$ so that the first two coordinates vanish modulo $w$. The new
vector has the form $(wa,wb,c)$. Cancellation of $w$ gives
$c=-af-bg_0$, so this vector equals $-ar-br_0$. Since $wE\subset S$,
it follows that $WH=wL$ lies in the $S$-span of $d,r,r_0$. Thus the
lifts generate $H$. Their images in \eqref{eq:fiber} form a basis,
so no proper subfamily generates.
\end{proof}

We can now prove the first main theorem. The two directions of its
local assertion require different arguments. The fiber calculation
applies over the maximal ideal, while all other primes admit a
Noetherian coefficient domain after localization.

\begin{proof}[Proof of Theorem~\ref{thm:main}]
Use the field $k$ and the local UFD $(A,\mm)$ constructed above.
Set $R=A+wV$ and $\nn=\mm+wV$ as in Proposition~\ref{prop:relations}.

\stage{The base domain.}
An element of $R$ is a unit exactly when its residue modulo $wV$
is a unit of $A$. Indeed, in that case its inverse in $V$ has residue
in $A$ and therefore lies in $R$. Thus $R$ is local with maximal ideal
$\nn$. Since $wV$ is a nonzero prime and $R/wV=A$, a chain of length
three in $A$ lifts to a chain of length four in $R$ by prepending
$(0)$. Conversely $\Frac(R)=K(w)$, since $R$ contains $A$ and $w$
and lies in $K(w)$. Its transcendence degree over $F_0$ is four.
The dimension bound used in Proposition~\ref{prop:local} gives
$\dim R=4$. Proposition~\ref{prop:pairs} with $n=0$ proves that $R$
is a GCD domain. By stable coherence of $A$ and Corollary~\ref{cor:one},
$R[T]$ is coherent.

\stage{Primes over $\nn$.}
Let $n\geq2$ and identify $R^{[n]}$ with $S[T_3,\ldots,T_n]$,
where $S=R[X,Y]$. The relations on $f,g_0,w$ extend from $H$ to
$H\otimes_S R^{[n]}$ by flatness of polynomial extension. At any prime
$Q$ with $Q\cap R=\nn$, the residue field $\kappa(Q)$ is an
$S/\nn S$-algebra. By \eqref{eq:fiber},
\[
 H\otimes_S\kappa(Q)
    \simeq (H/\nn H)\otimes_{F_0[X,Y]}\kappa(Q)
    \simeq \bigoplus_{j\geq0}\kappa(Q).
\]
A finitely generated module over the local ring $(R^{[n]})_Q$ has a
finite-dimensional residue space. The localized module of relations
therefore cannot be finitely generated. Thus the localized ideal on
these three generators is not finitely presented. Such primes exist
for each $n$ since $\nn R^{[n]}$ itself is prime, with quotient
$F_0^{[n]}$. Coherence passes to localizations, so $R^{[n]}$ is
not coherent. In particular the original ideal in $S$ is not finitely
presented, whereas every ideal on at most two generators is finitely
presented by Proposition~\ref{prop:pairs}.

\stage{Primes away from $\nn$.}
Suppose $Q\cap R\ne\nn$ and put $\qq=Q\cap A$. Since $x\in\mm$
and $wV=xwV$, one has $\mm R=\nn$. Hence $\qq\subsetneq\mm$.
Localizing at $A\setminus\qq$ gives
$(A\setminus\qq)^{-1}R=A_{\qq}+wV$, because multiplication by
any nonzero element of $A$ is bijective on $wV$.
Proposition~\ref{prop:local} makes $A_{\qq}$ Noetherian. Its polynomial
rings in finitely many variables are Noetherian, so all the required
prime contractions are finitely generated. Theorem~\ref{thm:criterion}
gives coherence of $(A_{\qq}+wV)^{[n]}$. A further localization gives
$(R^{[n]})_Q$, proving the other direction.
\end{proof}

%\subsection{Concluding remarks}
%The two finiteness assertions in the construction have different
%quantifiers. For each fixed matrix the proof of
%Proposition~\ref{prop:stable} reaches a finite stage that generates all
%its relations. For the single ideal $J_0$ no finite power of $x$ suffices
%to recover its saturation. Proposition~\ref{prop:degree} measures the
%same distinction in terms of polynomial degree. Reduction modulo $w$
%puts all these equations into the relations on one three-generated ideal.
%
%Three generators are optimal for this example. The dimension question
%is separate. Does there exist a local GCD domain of dimension at most
%three for which coherence holds in one polynomial variable and fails
%in two?

\bigskip

\paragraph{\bf Conflict of interest:}
The author declares no conflict of interest.

\medskip

\paragraph{\bf Use of Generative-AI tools declaration:}
ChatGPT (OpenAI) was used during revision to assist with mathematical checking, literature searches, language editing, organization, and LaTeX formatting. The author is responsible for the final text, mathematical arguments, and bibliographic accuracy.

\medskip

\paragraph{\bf Funding:}
This work was supported by the Basic Science Research Program through
the National Research Foundation of Korea (NRF), funded by the Ministry of Education (grant no.~RS-2026-25589739).


\begin{thebibliography}{99}

\bibitem{BSW}
J. Boynton and S. Sather-Wagstaff,
\href{https://doi.org/10.1016/j.jpaa.2016.02.004}{\emph{Coherence conditions in flat regular pullbacks}},
J. Pure Appl. Algebra \textbf{220} (2016), 3067--3087.

\bibitem{ChapmanGlaz}
S.~T. Chapman and S. Glaz,
\href{https://doi.org/10.1007/978-1-4757-3180-4_21}{\emph{One hundred problems in commutative ring theory}},
in \emph{Non-Noetherian Commutative Ring Theory},
Math. Appl. \textbf{520}, Kluwer Academic Publishers, Dordrecht,
2000, 459--476.

\bibitem{CMZ}
D. Costa, J.~L. Mott and M. Zafrullah,
\href{https://doi.org/10.1016/0021-8693(78)90289-2}{\emph{The construction $D+XD_S[X]$}},
J. Algebra \textbf{53} (1978), 423--439.

\bibitem{Glaz}
S. Glaz, \href{https://doi.org/10.1007/BFb0084570}{\emph{Commutative Coherent Rings}},
Lecture Notes in Math. \textbf{1371}, Springer-Verlag, Berlin, 1989.

\bibitem{GlazSchwarz}
S. Glaz and R. Schwarz,
\href{https://doi.org/10.1515/9783110278606.129}{\emph{Finiteness and homological conditions in commutative group rings}},
in \emph{Progress in Commutative Algebra 2},
De Gruyter, Berlin, 2012, 129--143.

\bibitem{GlazVasconcelos}
S. Glaz and W.~V. Vasconcelos,
\href{https://doi.org/10.1080/00927878408822998}{\emph{Flat ideals III}},
Comm. Algebra \textbf{12} (1984), 199--227.

\bibitem{GreenbergVasconcelos}
B.~V. Greenberg and W.~V. Vasconcelos,
\href{https://doi.org/10.1090/S0002-9939-1976-0417164-2}{\emph{Coherence of polynomial rings}},
Proc. Amer. Math. Soc. \textbf{54} (1976), 59--64.

\bibitem{Soublin}
J.-P. Soublin, \href{https://doi.org/10.1016/0021-8693(70)90050-5}{\emph{Anneaux et modules coh\'erents}},
J. Algebra \textbf{15} (1970), 455--472.

\bibitem{Stacks}
The Stacks Project Authors, \emph{The Stacks Project},
Chapter~10, Commutative Algebra,
\url{https://stacks.math.columbia.edu/}.

\end{thebibliography}
\end{document}